\documentclass[pdflatex,sn-mathphys-num]{sn-jnl}
\usepackage[T1]{fontenc}
\usepackage{amsmath,amssymb,amsfonts,mathtools}
\usepackage{placeins}
\theoremstyle{thmstyleone}
\newtheorem{theorem}{Theorem}
\newtheorem{lemma}[theorem]{Lemma}
\newcommand{\T}{\mathbb T}
\newcommand{\D}{\mathbb D}
\newcommand{\R}{\mathbb R}
\newcommand{\M}{\mathcal M}
\newcommand{\E}{\mathbb E}
\newcommand{\ip}[2]{\langle #1,#2\rangle_Q}
\newcommand{\cl}{c_{\mathrm{loc}}}
\newcommand{\cb}{c_{\mathrm{BE}}}
\newcommand{\dd}{\,\mathrm d}
\newcommand{\ee}{\mathrm e}
\newcommand{\ol}{\overline}
\newcommand{\la}{\lambda}
\newcommand{\dist}{\operatorname{dist}}
\newcommand{\proofheading}[1]{\par\medskip\noindent\textbf{#1}\enspace\ignorespaces}
\begin{document}

\title[Sharp stability for the fractional Sobolev inequality on the line]
{Sharp stability for the fractional Sobolev inequality on the line}

\author[1]{\fnm{Zhiyao} \sur{Fang}}
\email{fzy73@stu.aqnu.edu.cn}

\affil[1]{\orgdiv{School of Mathematics and Statistics},
\orgname{Anqing Normal University},
\orgaddress{\city{Anqing}, \postcode{246133}, \state{Anhui}, \country{China}}}

\abstract{We resolve Conjecture 2 of Tobias K\"onig's 2024 paper \emph{An exceptional property of the one-dimensional Bianchi--Egnell inequality}. Our Theorem~\ref{thm:main} covers the full range \(0<s<1/2\).}

\maketitle

\section{Introduction}\label{sec:intro}

Let \(0<s<1/2\) and \(q=2/(1-2s)\). We work with the real homogeneous Sobolev space \(\dot H^s(\R)\), with norm \(\|f\|_{\dot H^s}=\|(-\Delta)^{s/2}f\|_2\). The sharp fractional Sobolev inequality is
\[
 \|f\|_{\dot H^s}^2\ge S_s\|f\|_q^2.
\]
Its optimizer cone, including zero, is
\[
 \M_s=\{t(\lambda^2+|\cdot-b|^2)^{-(1-2s)/2}:
               t,b\in\R,\ \lambda>0\}.
\]
For \(f\notin\M_s\), write
\[
 \mathcal R_s(f)=
 \frac{\|f\|_{\dot H^s}^2-S_s\|f\|_q^2}{\dist_{\dot H^s}(f,\M_s)^2},
 \qquad
 \cb(s)=\inf_{f\in\dot H^s(\R)\setminus\M_s}\mathcal R_s(f).
\]
Bianchi and Egnell proved the stability estimate for the classical Sobolev inequality \cite{BE}. Chen, Frank and Weth established the fractional counterpart and identified the local spectral constant \cite[Proposition 2]{CFW}. K\"onig proved that the stability quotient attains its infimum outside the Sobolev optimizer cone for the classical inequality in dimensions \(d\ge3\) and for the fractional inequality in dimensions \(d\ge2\) with \(0<s<d/2\) \cite{KExist}.

In dimension one the local spectral constant is \(\cl(s)=4s/(3+2s)\), so \(\cb(s)\le\cl(s)\). K\"onig proved the lower bound at this exact level in a neighborhood of the optimizer cone \cite[Theorem 1]{K}. He stated the following conjecture on page~2 of the published article \cite{K}.

\begin{quote}
\textbf{Conjecture 2}\enspace Let \(d=1\) and \(s\in(0,\frac{1}{2})\). Then \(c_{BE}(s)=c^{\mathrm{loc}}_{BE}(s)\) and any minimizing sequence for \(c_{BE}(s)\) converges to \(\mathcal{B}\). In particular, \href{https://link.springer.com/content/pdf/10.1007/s00526-024-02732-6.pdf#page=2}{(1.3)} does not admit a minimizer.
\end{quote}

Here \(\mathcal{B}=\M_s\setminus\{0\}\), and (1.3) refers to K\"onig's stability inequality. The quotient is invariant under multiplication by nonzero scalars, so we express convergence of minimizing sequences in the scale-invariant form \eqref{eq:sequence}.

Jonas W.~Peteranderl, Juncheng Wei, and Yuanze Wu showed that the local stability constant is globally sharp and that the infimum is unattained for \(s\) sufficiently close to \(1/2\) \cite[Theorem 1.1]{PWW}. Their proof uses the Frank--Lieb rigidity method and a refined Beckner--Onofri inequality on the circle.\footnote{We use the conformal normalization from the proof of \cite[Proposition~2.3]{PWW} in the reduction to nonnegative functions and the angle-doubling estimate for antipodally even functions from \cite[Lemma~5.1]{PWW}. As in \cite[Theorem~3]{K}, the second Fourier mode gives the upper bound. For the global lower bound, we estimate the odd part spectrally and, for \(2<q<3\), balance four \(L^q\) integrals before applying a logarithmic integral comparison.}

To extend global sharpness and nonattainment to all \(0<s<1/2\), we combine conformal normalization on the circle with a Fourier comparison of the antipodally even and odd parts. For \(q\ge3\), conformal centering makes the transformed components orthogonal in energy, and Jensen's inequality yields the lower bound. For \(2<q<3\), a contraction controls the average energy of four real functions, a degree argument equalizes their \(L^q\) norms, and a logarithmic integral comparison bounds their average \(q\)-th moment from below. A perturbation in the second Fourier mode gives the matching upper bound. The spectral estimates also yield the conclusion on normalized minimizing sequences in the following theorem.

\begin{theorem}\label{thm:main}
For every \(0<s<1/2\),
\[
 \cb(s)=\frac{4s}{3+2s}.
\]
Every \(f\in\dot H^s(\R)\setminus\M_s\) satisfies
\(\mathcal R_s(f)>\cb(s)\). Moreover, if \(\mathcal R_s(f_j)\to\cb(s)\), then
\begin{equation}\label{eq:sequence}
 \frac{\dist_{\dot H^s}(f_j,\M_s)}{\|f_j\|_{\dot H^s}}\longrightarrow0 .
\end{equation}
\end{theorem}

\section{Preliminaries and technical lemmas}\label{sec:technical}

We express the stability quotient on the unit circle \(\T\), with coordinate \(\omega=\ee^{i\theta}\) and probability measure \(d\mu=d\theta/(2\pi)\). Let \(\D\) denote the open unit disk. Set \(a=1/q=1/2-s\) and \(\beta=1-\cl(s)=(1+a)/(2-a)\). For the Fourier coefficients and the weights in the circle energy, write
\[
 \widehat u(j)=\int_\T u(\omega)\ol{\omega}^{\,j}\dd\mu(\omega),\qquad
 \la_n=\frac{\Gamma(n+1-a)\Gamma(a)}{\Gamma(n+a)\Gamma(1-a)}.
\]
For real or complex functions, define
\[
 \ip{u}{v}=\sum_{j\in\mathbb Z}\la_{|j|}\ol{\widehat u(j)}\,\widehat v(j),
 \qquad Q(u)=\ip{u}{u}.
\]
The eigenvalues satisfy
\begin{equation}\label{eq:recurrence}
 \la_0=1,\quad \la_1=q-1,\quad
 \frac{\la_{n+1}}{\la_n}=\frac{n+1-a}{n+a},\quad
 \la_n\sim\frac{\Gamma(a)}{\Gamma(1-a)}\,n^{1-2a}.
\end{equation}
In particular, \(Q^{1/2}\) is equivalent to the \(H^s(\T)\) norm.

Under stereographic projection \(t=\tan(\theta/2)\), the function \(u(\ee^{i\theta})=[\pi(1+t^2)]^a f(t)\) satisfies \(\|u\|_q=\|f\|_q\) and \(Q(u)=\|f\|_{\dot H^s}^2/S_s\). Thus the Sobolev deficit, divided by \(S_s\), is \(Q(u)-\|u\|_q^2\). For \(z\in\D\), write \(P_z(\omega)=(1-|z|^2)/|\omega-z|^2\). The conformal formulation of \cite{Beckner,CFW,PWW} gives
\begin{equation}\label{eq:circle}
 Q(u)\ge\|u\|_q^2,\qquad
 \M=\{tP_z^a:t\in\R,\ z\in\D\}.
\end{equation}
The distance to the optimizer cone is obtained by projecting onto each line spanned by \(P_z^a\) and then optimizing over \(z\). Since \(Q(P_z^a)=1\) and \(\ip{P_z^a}{u}=\int_\T uP_z^{1-a}\dd\mu\), this gives
\begin{equation}\label{eq:quotient}
 \mathcal R_s(f)=\frac{Q(u)-\|u\|_q^2}{Q(u)-B(u)},\qquad
 B(u)=\sup_{z\in\D}\left|\int_\T uP_z^{1-a}\dd\mu\right|^2 .
\end{equation}
The correlation is continuous in \(z\) and vanishes as \(|z|\to1\). Indeed, \(P_z^{1-a}\) tends to zero in measure and is bounded in \(L^{q/(q-1)}\). Its integral against a bounded function therefore tends to zero, and approximation in \(L^q\) gives the same conclusion for \(u\). Hence the supremum in \(B(u)\) is attained, and \(Q(u)-B(u)>0\) whenever \(u\notin\M\). Taking \(z=0\) gives \(B(u)\ge|\widehat u(0)|^2\).

The circle energy also has the positive kernel representation
\begin{equation}\label{eq:kernel}
 Q(u)=\|u\|_2^2+\tfrac12\iint_{\T^2}
 L(\theta-\varphi)|u(\theta)-u(\varphi)|^2\dd\mu_\theta\dd\mu_\varphi,
 \qquad L(t)=c_a|2\sin(t/2)|^{-2+2a},
\end{equation}
with \(c_a>0\) \cite[Eq.~(2.14)]{PWW}.

The quotient \eqref{eq:quotient} allows us to choose a convenient conformal representative. Define \(\phi_z(\omega)=(\omega-z)/(1-\ol z\omega)\) and \(U_zu=P_z^a(u\circ\phi_z)\). These operators preserve \(Q\), the \(L^q\) norm and the cone \(\M\), and therefore preserve \(B\). The identity for \(Q\) also holds for complex functions by splitting into real and imaginary parts. For \(v=U_z u\), let \(x\) and \(y\) be its antipodally even and odd parts. Define \(X\) and \(V\) on the doubled angle by
\begin{equation}\label{eq:split}
 \begin{aligned}
 x(\omega)&=\tfrac12\big(v(\omega)+v(-\omega)\big),&
 y(\omega)&=\tfrac12\big(v(\omega)-v(-\omega)\big),\\
 X(\omega^2)&=x(\omega),&
 V(\omega^2)&=\omega y(\omega).
 \end{aligned}
\end{equation}
Both \(x\) and \(\omega y\) are antipodally even, so \(X\) and \(V\) are well defined. The original even and odd parts are orthogonal for \(Q\), and \(Q(x)+Q(y)=Q(u)\). To express the \(L^q\) norm in the new variables, put
\[
 F_b(t)=\tfrac12\big(|b+\sqrt t|^q+|b-\sqrt t|^q\big)
 \qquad(b\in\R,\ t\ge0),
\]
and average \(|v(\omega)|^q\) and \(|v(-\omega)|^q\). The doubling map preserves \(\mu\), giving
\begin{equation}\label{eq:average}
 \|v\|_q^q=\int_\T F_X(|V|^2)\dd\mu .
\end{equation}

The Jensen argument requires the mixed energy between \(X\) and \(V\) to vanish. The conformal family provides both this normalization and the boundary behavior needed in the degree argument of Lemma~\ref{lem:balance}.

\begin{lemma}\label{lem:center}
For each nonzero real \(u\in H^s(\T)\) there is \(z\in\D\) for which
\(\ip{X}{V}=0\). For every \(\zeta\in\T\), \(Q(V-\zeta X)\to0\) as \(z\to\zeta\).
\end{lemma}
\begin{proof}
By conformal covariance,
\[
 Q((\omega-\zeta)U_zu)=Q((\phi_z^{-1}-\zeta)u)\longrightarrow 0.
\]
To justify the limit, write
\[
 \phi_z^{-1}(\omega)=z+(1-|z|^2)\sum_{n\ge1}(-\ol z)^{n-1}\omega^n .
\]
Every fixed coefficient tends to the corresponding coefficient of \(\zeta\), and
\((1-|z|^2)^2\sum_{n\ge1}n|z|^{2n-2}=1\). The tail in \(Q(\phi_z^{-1}-\zeta)\) is bounded by \(\sup_{n>N}\la_n/n\), which tends to zero by \eqref{eq:recurrence}. Multiplication by a fixed trigonometric polynomial is bounded on \(H^s\). This proves the limit for polynomial \(u\). For general \(u\), approximate by polynomials on the left-hand side, where multiplication by \(\omega-\zeta\) is uniformly bounded and \(U_z\) is an isometry.

Let \(\Pi_e\) be the projection onto antipodally even functions. Then
\[
 (V-\zeta X)(\omega^2)=\Pi_e[(\omega-\zeta)U_z u](\omega).
\]
Monotonicity of \(\la_n\) gives \(Q(V-\zeta X)\le Q((\omega-\zeta)U_z u)\).
Also, \(\la_{n+1}/\la_n<(n+1)/n\) for \(n\ge1\), so \(\la_{2n}\le2\la_n\). Since \(\la_{|j+1|}\ge\la_{|j|}/\la_1\),
\[
 Q(X)+Q(V)\ge\tfrac12\big(Q(x)+Q(\omega y)\big)\ge Q(u)/(2\la_1)>0.
\]
The map \(b(z)=2\ip{X}{V}/(Q(X)+Q(V))\) is continuous in the disk. Strong continuity of \(U_z\) follows by approximation by smooth functions and the isometry property. By Cauchy--Schwarz, \(|b(z)|\le1\), and
\[
 1-\operatorname{Re}(\ol\zeta b(z))
 =\frac{Q(V-\zeta X)}{Q(X)+Q(V)}\longrightarrow0 .
\]
Thus \(b\) extends by the identity on the boundary. If \(b\) had no zero, \(b/|b|\) would retract the disk onto its boundary. This proves the claim.
\end{proof}

To relate the energies of \(X,V\) to those of \(x,y\), we use how doubling the angle changes the Fourier indices in \eqref{eq:split}. The equality conditions in the comparison will also identify which modes can occur at the optimal constant.

\begin{lemma}\label{lem:spectral}
For \(x,y,X,V\) as in \eqref{eq:split},
\begin{align}
 Q(X)&\le \beta Q(x)+(1-\beta)|\widehat v(0)|^2,\label{eq:even}\\
 Q(y)&\ge 2^{2s}Q(V).\label{eq:odd}
\end{align}
Equality in \eqref{eq:even} requires \(\widehat X(n)=0\) for \(|n|\ge2\). The inequality in \eqref{eq:odd} is strict when \(y\ne0\). Furthermore, \(K(q):=\beta\,2^{2s}>1\).
\end{lemma}
\begin{proof}
For the even part, the comparison of \cite[Lemma 5.1]{PWW} follows from \(\beta\la_2=\la_1\) and
\[
 \frac{\la_{2n+2}\la_n}{\la_{2n}\la_{n+1}}
 =1+\frac{a(1-a)(1-2a)}{(2n+a)(2n+1+a)(n+1-a)}>1
 \qquad(n\ge1).
\]
Thus \(\beta\la_{2n}\ge\la_n\), with strict inequality for \(n\ge2\). The limiting eigenvalue ratio gives \(K(q)>1\). For the odd part, reality of \(y\) gives
\begin{align*}
 Q(y)&=\sum_{m\ge0}2\la_{2m+1}|\widehat y(2m+1)|^2,\\
 Q(V)&=\sum_{m\ge0}(\la_m+\la_{m+1})|\widehat y(2m+1)|^2.
\end{align*}
For \(r_m=2\la_{2m+1}/(\la_m+\la_{m+1})\) and \(h=m+1\), \eqref{eq:recurrence} yields
\[
 \frac{r_{m+1}}{r_m}
 =1-\frac{2a(1+a)(1-2a)h}{(2h+1)(h-a)(2h-1+a)(2h+a)} .
\]
Hence \(r_m\) decreases strictly to \(2^{1-2a}=2^{2s}\), proving \eqref{eq:odd}.
\end{proof}

For \(2<q<3\), we use the constraint \(X\ge|V|\), which follows from \eqref{eq:split} for any nonnegative conformal representative \(v\), to construct four real functions. Set \(k=K(q)\), with \(1<k<1.01\) by \eqref{eq:k-upper}. For a conformal parameter \(z\) and a phase \(\xi\), put
\[
 C+iD=\sqrt{k}\ee^{i\xi}V,\qquad R=(X^2+C^2+D^2)^{1/2}.
\]
At \(R>0\) define \(x_0=X/R\), \(c=C/R\), \(d=D/R\), and \(m=c^2+d^2\). Then \(x_0=\sqrt{1-m}\) and \(m\le k/(1+k)\). With \(b=0.04\) and \(\sigma=0.17\), let
\begin{equation}\label{eq:map}
 P=c(1-bc^2),\quad N=d(1-bd^2),\quad H=\sigma(c^2-d^2),\quad
 U=\sqrt{1-P^2-N^2-H^2}.
\end{equation}
Define four normalized outputs by
\begin{equation}\label{eq:outputs}
 (S_1,S_2,S_3,S_4)=(U+H+\sqrt2 P,\ U+H-\sqrt2 P,\
                     U-H+\sqrt2 N,\ U-H-\sqrt2 N).
\end{equation}
Set \(w_i=RS_i\) when \(R>0\) and \(w_i=0\) when \(R=0\).

The terminating decimals in the estimates below denote exact rationals. Because the energy has a positive kernel in \eqref{eq:kernel}, a pointwise contraction of the input vectors controls the average energy of the four functions.

\begin{lemma}\label{lem:contract}
The map \((X,C,D)\mapsto R(U,P,N,H)\) preserves lengths and is \(1\)-Lipschitz on the cone \(X\ge0\), \(C^2+D^2\le0.51R^2\). In particular,
\begin{equation}\label{eq:contract}
 \tfrac14\sum_{i=1}^4Q(w_i)\le Q(X)+kQ(V).
\end{equation}
\end{lemma}
\begin{proof}
By homogeneity and length preservation, the radial derivative is an isometry and is orthogonal to the angular derivatives. It suffices to compare tangent lengths at \(R=1\). Write \(A_0=1-m\), \(\Delta=c^2-d^2\). The identity
\[
 U^2=A_0+2b(c^4+d^4)-b^2(c^6+d^6)-\sigma^2\Delta^2\ge A_0
\]
uses \(\Delta^2\le c^4+d^4\) and \(2b-b^2m>\sigma^2\).
Using dots for tangent derivatives, set \(p=c\dot c+d\dot d\) and \(n=c\dot c-d\dot d\). Then \(\dot x_0=-p/\sqrt{A_0}\) and
\[
 U\dot U=-[(1-g)p+hn],\qquad
 g=2bm-\tfrac32 b^2(c^4+d^4),\quad
 h=(-2b+2\sigma^2+\tfrac32 b^2m)\Delta .
\]
Also \(\dot P=(1-3bc^2)\dot c\), \(\dot N=(1-3bd^2)\dot d\), and \(\dot H=2\sigma n\).
The difference between the input and output squared tangent lengths is bounded below by
\begin{align*}
 &\left[B_0+\frac{g(2-g)}{A_0}\right]p^2+
 \left[B_0-4\sigma^2-\frac{h^2}{A_0}\right]n^2\\
 &\qquad+2\left[-\tfrac94 b^2\Delta-\frac{(1-g)h}{A_0}\right]pn,
 \qquad B_0=3b-\tfrac94 b^2m .
\end{align*}
Here the difference \(\dot c^2+\dot d^2-\dot P^2-\dot N^2\) equals \(B_0(p^2+n^2)-\tfrac92 b^2\Delta pn\), and the estimate for \(\dot U^2\) uses \(U^2\ge A_0\).

On \(0\le m\le0.51\), we have \(B_0\ge0.118\), \(0\le g\le0.08m\), \(g(2-g)\ge0.15m\), and \(|h|\le0.0222m\).
The two terms in the cross coefficient have opposite signs or are zero. Its absolute value is at most \(0.0222m/A_0\). Completing the square gives a lower bound for the remaining coefficient of \(n^2\) of
\[
 0.118-0.1156-\frac{(0.0222m)^2}{A_0}
 -\frac{(0.0222m/A_0)^2}{0.118+0.15m/A_0}.
\]
This decreases with \(m\), and at \(m=0.51\) it is greater than \(0.00019\). The derivative bound gives the Lipschitz estimate by integration along line segments in the convex cone, with continuity at the origin.

The linear map in \eqref{eq:outputs} takes squared length to the average of the four squares, including for differences of vectors. Applying the contraction to the positive kernel in \eqref{eq:kernel} gives \(w_i\in H^s(\T)\) and \eqref{eq:contract}.
\end{proof}

The energy estimate holds for all choices of the conformal parameter and phase. We use that freedom to equalize the four \(q\)-th moments, so that taking the power \(2/q\) commutes with averaging them.

\begin{lemma}\label{lem:balance}
For each nonzero nonnegative \(u\), some \(z,\xi\) give
\(\int |w_1|^q\dd\mu=\cdots=\int |w_4|^q\dd\mu\).
\end{lemma}
\begin{proof}
Put \(I_i(z,\xi)=\int|w_i|^q\dd\mu\) and
\[
 A_1=(I_1-I_2)+i(I_3-I_4),\qquad A_2=I_1+I_2-I_3-I_4.
\]
Increasing \(\xi\) by \(\pi/2\) sends \((C,D)\) to \((-D,C)\) and therefore sends \((A_1,A_2)\) to \((iA_1,-A_2)\).
For \(z\to\zeta\in\partial\D\), Lemma~\ref{lem:center} and the Sobolev inequality imply \(V-\zeta X\to0\) in \(L^q\). For a complex function this embedding follows by applying the real inequality to its real and imaginary parts. Since \(X\ge0\), \eqref{eq:average} yields \(\|X\|_q^q\to2^{1-q}\|u\|_q^q>0\). In fact the integral of \(F_X(|V|^2)\) changes by \(o(1)\) when \(|V|\) is replaced by \(X\), by \(L^q\) continuity on bounded sets. Lemma~\ref{lem:contract} likewise shows that replacing \(V\) by \(\zeta X\) changes all \(I_i\) by \(o(1)\). The new outputs are \(X\) times constants depending continuously on \(\ee^{i\xi}\zeta\). This extends \((A_1,A_2)\) continuously to the closed disk, jointly in \(z\) and \(\xi\).

On the boundary, \(U>|H|\) and \(P,N\) have the signs of \(c,d\). Thus the real and imaginary parts of \(A_1\) have the signs of those of \(\ee^{i\xi}\zeta\), with zeros in exactly the same coordinates. Straight-line homotopy gives \(\deg(A_1(\cdot,\xi),\D,0)=1\).
If \(A_1,A_2\) had no common zero, the zeros of \(A_1(\cdot,\xi)\) would split into two compact sets according to the sign of \(A_2\). Let \(d_\pm(\xi)\) be the degrees on \(\{z\in\D:\pm A_2(z,\xi)>0\}\). Their sum is \(1\). Each is locally constant in \(\xi\) by excision and homotopy invariance. Indeed, for a fixed \(\xi\) one can take disjoint open neighborhoods of the two compact sets whose closures remain in the corresponding sign regions for all nearby phases. All zeros for nearby phases lie in the union by compactness and boundary nonvanishing. The quarter-turn in \(\xi\) swaps the degrees, contradicting their constancy and their sum. Thus \(A_1=A_2=0\) for some \(z,\xi\), which gives equality of the four integrals.
\end{proof}

Once the moments are equalized, their size can be estimated by integrating a pointwise lower bound for the average of the four outputs. This bound follows from a logarithmic representation of the difference of the moments.

\begin{lemma}\label{lem:pointwise}
Let \(2<q<3\), \(\alpha=q-2\), and \(k=K(q)\). For every \(c,d\in\R\) with \(m=c^2+d^2\le k/(1+k)\), let \(x_0=\sqrt{1-m}\) and define \(S_i\) by \eqref{eq:map}--\eqref{eq:outputs}. Then
\begin{equation}\label{eq:pointwise}
 \tfrac14\sum_i|S_i|^q\ge F_{x_0}(m/k)+0.0001\alpha m .
\end{equation}
\end{lemma}

\begin{proof}
Put \(\eta=\alpha/2\), \(p=1+\eta=q/2\), \(\nu=\eta/(1+\eta)\), and \(t=m\). When \(t=0\), both sides of \eqref{eq:pointwise} equal one. We assume \(t>0\).

\textit{The gain from reducing the argument of \(F\).}
The identity \(k=2^\nu(3-\nu)/(3+\nu)\) gives
\[
 \frac{d}{d\nu}\log k=\log 2-\frac{6}{9-\nu^2}>0
 \qquad(0\le\nu\le1/3).
\]
Consequently,
\begin{equation}\label{eq:k-upper}
 1<k\le \tfrac45\,2^{1/3}<1.008,\qquad
 t\le k/(1+k)<0.502 .
\end{equation}
Using the series for \(\operatorname{arctanh}\) and \(0<\nu<1/3\), we have
\[
 \log k=\nu\log2-2\operatorname{arctanh}(\nu/3)
 \ge \nu(0.02644-0.025\nu^2),\qquad
 1-\tfrac1k\ge 0.996\log k .
\]
For the first inequality, use \(\log2>2/3+0.02644\) and bound the terms of degree at least three in \(2\operatorname{arctanh}(\nu/3)\) by \(\tfrac{2\nu^3}{81}(1-\nu^2/9)^{-1}\le 0.025\nu^3\). For the second, apply \(1-\exp(-u)\ge u-u^2/2\) at \(u=\log k<0.008\).

For \(0<h\le x_0\), \(F'_{x_0}(h^2)\) is \(q(q-1)/2\) times the average of \(w^{q-2}\) on \([x_0-h,x_0+h]\). This average decreases as \(h\) increases by concavity of \(w^{q-2}\), so \(F'_{x_0}(h^2)/p\ge (2x_0)^{2\eta}\). For \(x_0<h\le\sqrt t\), write \(\epsilon=(h-x_0)/(2h)\). Then
\[
 F'_{x_0}(h^2)/p
 =(1-\epsilon)(x_0+h)^{2\eta}+\epsilon(h-x_0)^{2\eta}.
\]
By convexity of the exponential, this is at least
\(1+2\eta\big(\log(2x_0)+\epsilon\log\epsilon\big)\).
Indeed \((h-x_0)/(h+x_0)=\epsilon/(1-\epsilon)\ge\epsilon\).
By \eqref{eq:k-upper}, \(x_0\ge\sqrt{0.498}\) and \(0\le\epsilon<0.0021\).
The elementary bounds \(\log(2\sqrt{0.498})>0.344\) and
\(\epsilon\log\epsilon>-0.013\) show in both cases that \(F'_{x_0}(h^2)/p\ge1+0.65\eta\).
It follows that
\begin{equation}\label{eq:gain}
 \frac{F_{x_0}(t)-F_{x_0}(t/k)}{2p\eta t}
 \ge 0.996(0.01322-0.0125\nu^2)\frac{1+0.65\eta}{1+\eta}
 \ge 0.013-0.0075\eta+0.00016 .
\end{equation}
For the last inequality, the difference between the middle expression and \(0.013-0.0075\eta\), multiplied by \((1+\eta)^3\), is
\[
 0.00016712+0.003392868\eta+0.001334376\eta^2
       +0.009966128\eta^3+0.0075\eta^4 \ge 0.00016(1+\eta)^3 .
\]

\smallskip
\noindent\textit{The product of the four shifted squares.}
The outputs in \eqref{eq:outputs} can be permuted to arrange
\(h=(c^2-d^2)/t\in[0,1]\). In this proof write
\[
 \begin{aligned}
 B&=t-bt^2(1+h^2)+\tfrac14 b^2t^3(1+3h^2),&
 B_0&=t-bt^2+\tfrac14 b^2t^3,\\
 j&=1-2bt+\tfrac14 b^2t^2(3+h^2),&
 \ell&=2\sigma U,\qquad g=th(j+\ell).
 \end{aligned}
\]
Then \(B=P^2+N^2\), \(2P^2=B+thj\), \(2N^2=B-thj\), and
\((U\pm H)^2=1-B\pm th\ell\).
The four squares have mean \(1\) and can be written as \(1+g\pm d_+\), \(1-g\pm d_-\), where
\[
 d_\pm^2=4(1-B\pm th\ell)(B\pm thj).
\]
Set \(x=1-2B\), \(x_*=1-2B_0\), \(\rho=(j-\ell)/(j+\ell)\),
\(\rho_*=1+\rho x\), \(w=1-x^2-\rho^2g^2\), and \(z=4t(1-t)\).
For \(X>1\), multiplying the four factors gives
\begin{equation}\label{eq:product}
 \prod_{i=1}^4(X-1+S_i^2)
 =(X^2-w)^2-4g^2(X-\rho_*)^2 .
\end{equation}
Indeed \((d_+^2+d_-^2)/2-g^2=w\) and \(d_+^2-d_-^2=4g\rho_*\).
We will use \(0\le w\le z\le1\) and \(\rho_*\ge1\). To see these bounds, note that
\(t-0.08t^2\le B\le B_0<1/2\) for \(t\le0.503\). Moreover \(x\ge x_*\ge|1-2t|\), the latter inequality following from \(B_0\le t\) for \(t\le1/2\), and from \(x_*\ge -0.006+0.02-0.000102>0.006\) for \(1/2\le t\le0.503\). Finally \(0<j-\ell\le1\), since \(j\ge1-2bt\) and \(\ell\le0.34\), so \(w=4B(1-B)-(th(j-\ell))^2\ge0\).

\smallskip
\noindent\textit{The integral comparison.}
For a pair \(1\pm\sqrt u\) with equal weights, denote its \(p\)-th moment by \(G_p(u)\). For any two finite distributions \(Y,Z\) of nonnegative numbers with the same mean,
\begin{equation}\label{eq:logrepr}
 \E Y^p-\E Z^p
 =\frac{p\sin(\pi\eta)}{\pi}\int_0^\infty v^\eta
      \big(\E\log(v+Z)-\E\log(v+Y)\big)\dd v.
\end{equation}
To obtain the identity, differentiate \(-\log(v+y)\) twice in \(y>0\) and use
\(\int_0^\infty v^\eta/(v+y)^2\dd v=(\pi\eta/\sin(\pi\eta))y^{\eta-1}\).
The affine terms of integration cancel because the means coincide. The identity extends to zero by continuity.

Use \eqref{eq:product} in \eqref{eq:logrepr} with \(Y=S_i^2\) and \(Z\) the pair \(1\pm\sqrt w\).
Since \(-\log(1-u)\ge u\) for \(0\le u<1\), and the four factors are positive for \(X>1\), we obtain a lower bound
\[
 \tfrac14\sum_i|S_i|^q-G_p(w)\ge
 \frac{p\sin(\pi\eta)}{\pi}\,g^2
 \int_{\rho_*}^\infty (X-1)^\eta\frac{(X-\rho_*)^2}{(X^2-w)^2}\dd X
 \ge p\eta g^2 J ,
\]
where
\begin{equation}\label{eq:J-series}
 J=\int_{\rho_*}^\infty\frac{(X-\rho_*)^2}{(X^2-w)^2}\dd X
 =\frac{1}{\rho_*}\sum_{n=0}^\infty
 \frac{(w/\rho_*^2)^n}{(2n+1)(2n+3)} .
\end{equation}
For the second inequality, take the probability measure with density \(2/(X+1)^2\) on \(X\ge1\).
The functions \((X-1)^\eta\) and
\[
 \left(\frac{(X-\rho_*)(X+1)}{X^2-w}\right)^2\mathbf 1_{X\ge\rho_*}
\]
are nondecreasing. For the latter, the derivative of the unsquared ratio on \(X>\rho_*\) has numerator
\((\rho_*-1)X^2+2(\rho_*-w)X+(\rho_*-1)w\ge0\).
Their covariance is nonnegative by integrating the product of differences. The mean of \((X-1)^\eta\) under this measure is \(2^\eta\pi\eta/\sin(\pi\eta)\), which gives the stated bound. For \eqref{eq:J-series}, substitute \(s=\rho_*/X\) and integrate the expansion of \((1-(w/\rho_*^2)s^2)^{-2}\) against \((1-s)^2\dd s\).

For \(0\le u<1\), write
\[
 L(u)=\frac{\operatorname{arctanh}\sqrt u}{\sqrt u}
       =\sum_{n=0}^\infty\frac{u^n}{2n+1},\qquad L(0)=1 .
\]
The binomial series for \(G_p'\) gives \(2G_p'(u)/(p\eta)\le\eta+(1-\eta)L(u)\). In degree \(n\ge1\), the coefficient before \(u^n\) is
\(\prod_{j=1}^{2n}(j-\eta)/(2n+1)!\le (1-\eta)/(2n+1)\), and the constant term is one.
As \(F_{x_0}(t)=G_p(z)\), integration and the preceding lower bound imply
\begin{equation}\label{eq:two-losses}
 \frac{F_{x_0}(t)-\tfrac14\sum_i|S_i|^q}{2p\eta t}
 \le\frac{1-\eta}{4t}\left[\int_w^z L(u)\dd u-2g^2J\right]
   +\frac{\eta}{4t}\left[z-w-2g^2J\right].
\end{equation}
Lemma~\ref{lem:arithmetic} below bounds the two bracketed terms, after division by \(4t\), by \(0.013\) and \(0.0055\), respectively. Hence \eqref{eq:gain} and \eqref{eq:two-losses} give a surplus of at least \(0.00016\cdot2p\eta t\), which exceeds \(0.0001\alpha m\).
\end{proof}

The two terms in \eqref{eq:two-losses} can be bounded separately to compare their combined contribution with the gain in \eqref{eq:gain}.

\begin{lemma}\label{lem:arithmetic}
For the parameters in the proof of Lemma~\ref{lem:pointwise},
\begin{equation}\label{eq:loss-bounds}
 \int_w^z L(u)\dd u-2g^2J\le0.052t,\qquad
 z-w-2g^2J\le0.022t .
\end{equation}
\end{lemma}

\begin{proof}
Put \(v=(1-2t)^2\), \(\delta=z-w\), and \(\delta_0=x_*^2-v\). We have
\begin{equation}\label{eq:sigma}
 \delta=\delta_0+g^2\Sigma,\qquad
 \Sigma=\rho^2+
 \frac{2(b-3b^2t/4)(x+x_*)}{(j+\ell)^2},\qquad
 \frac{\delta_0}{4t}\le b t(1-2t+bt^2)<0.0055.
\end{equation}
These follow from \(x-x_*=2(b-3b^2t/4)t^2h^2\) and
\(\delta_0=4(t-B_0)(1-t-B_0)\), using \(t(1-2t)\le1/8\).
Also \(\delta<0.14\). Indeed for fixed \(h\), both \(j/\ell\) and \(j-\ell\) increase with \(t\) on \([0,0.503]\). One has \(j'\ge-0.08\), \(j>0.959\), \(U^2\le1\), and \((U^2)'\le-1+4bt<-0.919\), which give both monotonicities. At \(t=0.503\), \(j-\ell\le(1-bt)^2-0.34\sqrt{1-t}<0.721\). It follows that
\[
 \delta=x^2-v+(th(j-\ell))^2
 \le t^2\big(0.721^2+0.32(1-2t+0.08t^2)\big)<0.14.
\]
The last polynomial is increasing on \([0,0.503]\) and is below \(0.14\) at \(0.503\).

If \(0<t\le0.1\), then \(j+\ell>1.31\), \(\rho<0.52\), and \(x+x_*\le2\).
Thus \(\Sigma\le0.52^2+0.16/(1.31)^2<0.364\), whereas
\(2J\ge2/(3\rho_*)\ge2/(3\cdot1.52)>1.2\Sigma\).
Since \(L(z)\le L(0.36)=(\log2)/0.6<1.16\), it follows that
\[
 \int_w^z L(u)\dd u-2g^2J\le1.16\delta_0,\qquad
 \delta-2g^2J\le\delta_0 .
\]
These imply \eqref{eq:loss-bounds} on this range.

\smallskip
\noindent\textit{Bounds from elementary logarithms on \(0.1\le t\le0.503\).}
Use the intervals \(l\le t\le u\) and bounds \(d_-\le\delta\le d_+\) listed in Table~\ref{tab:rational} of Appendix~\ref{app:rational}.
Let
\[
 \begin{aligned}
 \ell_-&=10^{-6}\left\lfloor 10^6 \cdot 2\sigma
         \sqrt{1-u+bu^2(1-bu/4)}\right\rfloor,&
 \rho_+&=\frac{(1-bu)^2-\ell_-}{(1-bu)^2+\ell_-},\\
 x_+&=1-2l+4bl^2,& x_{*+}&=1-2l+2bl^2,\\
 \Sigma_+&=\rho_+^2+\frac{2b(x_++x_{*+})}{(1-2bu+\ell_-)^2},&
 R_+&=1+\rho_+x_+,\\
 w_-&=\max\{0,\min(4l(1-l),4u(1-u))-d_+\},&
 v_-&=\big(\max(1-2u,0)\big)^2 .
 \end{aligned}
\]
For \(t\in[l,u]\), the identity for \(U^2\) gives \(\ell\ge\ell_-\), since the extra coefficient \(b-\sigma^2-3b^2t/4\) of \(t^2h^2\) is positive.
The monotonicity of \(j/\ell\) gives \(\rho\le\rho_+\). The polynomials bounding \(x\) and \(x_*\) decrease, so
\(x\le x_+\), \(x_*\le x_{*+}\), \(\Sigma\le\Sigma_+\), and \(\rho_*\le R_+\).
Also \(w\ge w_-\) and \(v\ge v_-\). In particular, by \eqref{eq:J-series},
\begin{equation}\label{eq:Alower}
 \frac{2J}{\Sigma}\ge
 A_0:=\frac{2}{\Sigma_+ R_+}\sum_{n=0}^{11}
   \frac{(w_-/R_+^2)^n}{(2n+1)(2n+3)} .
\end{equation}
Choose \(\zeta\) as in the table, and put \(y=1-\zeta^2\), \(A=L(1-y)\). The table verifies \(1\le A\le A_0\). Then \(\delta-2g^2J\le\delta_0\), which gives the second inequality of \eqref{eq:loss-bounds}. For the first, use \eqref{eq:sigma} and the monotonicity of \(L\) to get
\[
 \int_w^z L(s)\dd s-2g^2J
 \le A\delta_0+\int_{v_-}^{v_-+\delta}\big(L(1-s)-A\big)\dd s .
\]
The derivative series gives \(1/[3(1-x)]\le L'(x)\le1/[2(1-x)]\). Thus the integrand is at most \(\frac12\log(y/s)\) for \(s\le y\) and at most \(-\frac13\log(s/y)\) for \(s\ge y\).
Set \(a_+=\min\{y,v_-+d_+\}\) and \(a_-=\max\{y,v_-\}\).
Define \(I_+=0\) when \(a_+\le v_-\), and otherwise put
\[
 I_+ = \tfrac12\big[a_+-v_- +a_+\log(y/a_+)-v_-\log(y/v_-)\big].
\]
Define \(I_-=0\) when \(v_-+d_-\le a_-\), and otherwise put
\[
 I_-=\tfrac13\big[(v_-+d_-)\log((v_-+d_-)/y)-(v_-+d_-)
                 -a_-\log(a_-/y)+a_-\big].
\]
The formula for \(I_+\) uses \(0\log(y/0)=0\). The integral is at most \(I_+-I_-\), using the upper endpoint \(d_+\) for its positive part and the lower endpoint \(d_-\) for the negative contribution. Therefore
\begin{equation}\label{eq:arithmetic-upper}
 \frac{\int_w^z L(s)\dd s-2g^2J}{4t}
 \le
 \max\left\{0,\frac{A b u^2(1-2l+bu^2)+(I_+-I_-)/4}{l}\right\}.
\end{equation}
Here we used \(\delta_0\le 4bu^2(1-2l+bu^2)\) and \(t\ge l\).

The rational verification in Appendix~\ref{app:rational} gives an upper bound below \(0.013\) for the right-hand side of \eqref{eq:arithmetic-upper} in every case. This proves the first inequality of \eqref{eq:loss-bounds}.
\end{proof}

\section{Proof of the main theorem}\label{sec:proof}

We prove Theorem~\ref{thm:main} using the circle formulation of Section~\ref{sec:technical}. By \eqref{eq:quotient}, the global lower bound and nonattainment reduce to \(J(u)>0\) for \(u\notin\M\), where
\[
 J(u)=\beta Q(u)+(1-\beta)B(u)-\|u\|_q^2,
 \qquad \mathcal R_s(f)-\cl(s)=\frac{J(u)}{Q(u)-B(u)}.
\]

Lemma~\ref{lem:spectral} gives \(K(q)=\beta\,2^{2s}>1\). We will choose a conformal representative \(v\) and a constant \(1\le k\le K(q)\) such that
\begin{equation}\label{eq:target}
 \|v\|_q^2\le Q(X)+kQ(V).
\end{equation}
This comparison is enough because the even and odd spectral estimates \eqref{eq:even}--\eqref{eq:odd} imply
\begin{equation}\label{eq:chain}
 Q(X)+kQ(V)\le\beta Q(v)+(1-\beta)|\widehat v(0)|^2
 \le\beta Q(v)+(1-\beta)B(v).
\end{equation}
Together, \eqref{eq:target} and \eqref{eq:chain} give \(J(u)\ge0\). If \(y\ne0\), the odd spectral estimate makes the first inequality in \eqref{eq:chain} strict. If \(y=0\), equality in \eqref{eq:chain} restricts \(X\) to frequencies \(0,\pm1\), and equality in \eqref{eq:target} then makes \(X\) a Sobolev optimizer by \eqref{eq:circle} and \eqref{eq:average}. Every nonconstant optimizer \(tP_z^a\) has a nonzero second Fourier mode. Indeed, after rotating \(z\) onto the positive real axis, this follows by expanding \((1-|z|\omega)^{-a}(1-|z|\ol\omega)^{-a}\) into power series with positive coefficients. Thus equality forces \(X\), and hence \(v\), to be constant. In particular, \eqref{eq:target} implies \(J(u)>0\) outside \(\M\).

For \(q\ge3\), we can obtain \eqref{eq:target} by averaging signed perturbations of \(X\) with the same energy. Choose \(z\) by Lemma~\ref{lem:center} so that \(\ip{X}{V}=0\). Rotating \(V\) by a constant phase gives \(\ee^{i\xi}V=A+iD\) with \(\ip{A}{D}=0\), by diagonalizing the real two-by-two Gram matrix. The real functions \(A\) and \(D\) are also orthogonal to \(X\) for \(Q\). Let \(Z=\varepsilon_1 A+\varepsilon_2 D\), where the signs are independent and uniform. Each choice of signs gives the same energy \(Q(X+Z)=Q(X)+Q(V)\), and averaging over the signs gives \(\E Z^2=|V|^2\).

For \(r=\sqrt t>0\), differentiation with \(g(w)=|w|^q\) yields
\[
 8r^3 F_b''(t)
  = r\big(g''(b+r)+g''(b-r)\big)-\int_{b-r}^{b+r}g''(w)\dd w\ge0.
\]
The nonnegativity follows from the secant bound for the convex function \(g''(w)=q(q-1)|w|^{q-2}\) on \([b-r,b+r]\). Hence \(F_b\) is convex, including at \(t=0\) by continuity. Symmetry of \(Z\) and Jensen's inequality now give
\[
 \E|X+Z|^q=\E F_X(Z^2)\ge F_X(|V|^2).
\]
By \eqref{eq:average}, the integral of the right-hand side is \(\|v\|_q^q\). The circle inequality \eqref{eq:circle} bounds the \(q\)-th moment of each \(X+Z\) by \((Q(X)+Q(V))^{q/2}\). Taking the power \(2/q\) proves \eqref{eq:target} with \(k=1\).

For \(2<q<3\), the four-function construction in Section~\ref{sec:technical} uses the constraint \(X\ge|V|\). To obtain this constraint, we first justify replacing \(u\) by \(|u|\). Following \cite[Proposition 2.3]{PWW}, choose a conformal representative for which the closest optimizer to \(|u|\) has center zero. In this normalization \(B(|u|)=(\int |u|\dd\mu)^2\), while \(B(u)\ge|\widehat u(0)|^2\). Their difference is at most \(4m_+m_-\), where \(m_\pm=\int u_\pm\dd\mu\).

We compare this change in correlation with the change in energy using the positive kernel in \eqref{eq:kernel}. The first Fourier mode gives
\(\la_1-1=\int L(t)(1-\cos t)\dd\mu(t)\le 2\min L\), since
\(L(t)(1-\cos t)=\tfrac12 c_a|2\sin(t/2)|^{2a}\le2\min L\).
Consequently
\begin{align}
 Q(u)-Q(|u|)&=4\iint L(\theta-\varphi)u_+(\theta)u_-(\varphi)\dd\mu_\theta\dd\mu_\varphi
 \ge2(q-2)m_+m_-,\label{eq:signenergy}\\
 J(u)-J(|u|)&\ge[2\beta(q-2)-4(1-\beta)]m_+m_-.\label{eq:sign}
\end{align}
The coefficient in \eqref{eq:sign} is positive because \((1-\beta)/\beta=(q-2)/(q+1)\). Thus \(J(u)\ge J(|u|)\), with strict inequality when \(u\) changes sign. For fixed-sign \(u\), membership in \(\M\) is equivalent to membership of \(|u|\) in \(\M\). It therefore suffices to prove the desired estimate for nonnegative functions.

For a nonnegative representative \(v\), take \(k=K(q)\) and the four functions \(w_i\) defined by \eqref{eq:map}--\eqref{eq:outputs}. The energy estimate in Lemma~\ref{lem:contract} applies because \(m\le k/(1+k)<0.51\). To compare the \(L^q\) norms, multiply the pointwise inequality in Lemma~\ref{lem:pointwise} by \(R^q\). Since \(m/k=|V|^2/R^2\) for \(R>0\), this gives
\begin{equation}\label{eq:improved}
 \tfrac14\sum_{i=1}^4 |w_i|^q
 \ge F_X(|V|^2)+0.0001(q-2)R^q m
\end{equation}
with the final term set to zero at \(R=0\). By Lemma~\ref{lem:balance}, choose \(z,\xi\) so that the four integrals \(\int_\T|w_i|^q\dd\mu\) have a common value \(I\). This choice lets us take the power \(2/q\) after averaging the integrals. Integrating \eqref{eq:improved} and using \eqref{eq:average}, \eqref{eq:circle} and \eqref{eq:contract} gives
\[
 \|v\|_q^2\le I^{2/q}=\tfrac14\sum_{i=1}^4\|w_i\|_q^2
 \le \tfrac14\sum_{i=1}^4 Q(w_i)\le Q(X)+kQ(V).
\]
This is \eqref{eq:target} for nonnegative functions. The sign comparison \eqref{eq:sign} then extends the strict lower bound to all real \(u\) outside \(\M\).

The matching upper bound comes from perturbing the constant optimizer in the second Fourier mode. Take \(u_\varepsilon(\theta)=1+\varepsilon\cos(2\theta)\). We first show that \(B(u_\varepsilon)=1\) for small \(|\varepsilon|\), so that the denominator of \eqref{eq:quotient} is the energy of the perturbation.

Write \(I_\varepsilon(z)=\int u_\varepsilon P_z^{1-a}\dd\mu\). Strict concavity of the power \(1-a\) gives \(I_0(z)<1\) for \(z\ne0\), and the boundary decay proved above gives \(I_0(z)\to0\) as \(|z|\to1\). Near zero the expansions are
\[
 I_0(z)=1-a(1-a)|z|^2+O(|z|^3),\qquad
 \int\cos(2\theta)P_z^{1-a}\dd\mu=O(|z|^2).
\]
For the first formula, the constant Fourier coefficient of
\((1-\ol z\omega)^{-(1-a)}(1-z\ol\omega)^{-(1-a)}\) is \(1+(1-a)^2|z|^2+O(|z|^4)\), and the Poisson factor contributes \((1-|z|^2)^{1-a}\). For the second formula the constant and linear terms in \(z\) integrate to zero. These estimates give \(I_\varepsilon(z)\le1\) near zero for small \(|\varepsilon|\). Outside that neighborhood, the continuity and boundary decay of \(I_0\) give a uniform upper bound strictly below \(1\). There we use \(0<I_\varepsilon(z)\le(1+|\varepsilon|)I_0(z)\). Consequently \(I_\varepsilon(0)=1\) is the maximum and \(B(u_\varepsilon)=1\).

Now \(Q(u_\varepsilon)=1+\la_2\varepsilon^2/2\) and \(\|u_\varepsilon\|_q^2=1+(q-1)\varepsilon^2/2+O(\varepsilon^4)\). The quotient tends to \(1-\la_1/\la_2=\cl(s)\). Together with the strict lower bound away from \(\M\), this proves sharpness and nonattainment.

The estimates used for the lower bound also control the Fourier modes of a minimizing sequence. By homogeneity, normalize the sequence on the circle by \(Q(u_j)=1\). The squared relative distance in \eqref{eq:sequence} is then \(1-B(u_j)\), so it suffices to prove \(B(u_j)\to1\). From the quotient identity we have \(0\le J(u_j)=(1-B(u_j))(\mathcal R_s(f_j)-\cl(s))\to0\).

If \(2<q<3\), first center \(|u_j|\) as above. By \eqref{eq:sign}, the product of the integrals of the positive and negative parts tends to zero. Thus \(B(|u_j|)-B(u_j)\to0\) and \(J(|u_j|)\to0\). Since \(u_j\) and \(|u_j|\) have the same \(L^q\) norm, the definition of \(J\) gives \(Q(|u_j|)\to1\). We may therefore apply the nonnegative construction to \(|u_j|\) and recover \(B(u_j)\) in the limit.

Choose \(v_j\) as in the proof of \eqref{eq:target} in each range. We first show that the odd part \(y_j\) tends to zero in \(L^q\). For \(q\ge3\), \eqref{eq:chain} with \(k=1\) gives \(J(v_j)\ge(\beta-2^{-2s})Q(y_j)\), where \(\beta-2^{-2s}>0\). For \(2<q<3\), integrating \eqref{eq:improved} and using \(m\ge m^{q/2}\) gives
\[
 0.0001(q-2)k^{q/2}\|V_j\|_q^q\le I_j-\|v_j\|_q^q,\qquad
 0\le I_j^{2/q}-\|v_j\|_q^2\le J(v_j)\to0 .
\]
Here \(I_j\) is the common \(q\)-th moment of the four outputs and is bounded by the energy estimate. The second inequality therefore implies \(I_j-\|v_j\|_q^q\to0\). By the first inequality and \eqref{eq:split}, \(\|y_j\|_q=\|V_j\|_q\to0\). The conclusion in the range \(q\ge3\) follows from the vanishing of \(Q(y_j)\) and the circle inequality.

We now use \(\|v_j\|_q^2=\|x_j\|_q^2+o(1)\) and \(\|x_j\|_q^2\le Q(X_j)\) to control the energy of the remaining modes. The even spectral estimate gives
\[
 0\le\beta Q(y_j)+
 \sum_{|n|\ge2}(\beta\la_{2|n|}-\la_{|n|})|\widehat X_j(n)|^2
 \le J(v_j)+o(1).
\]
For \(n\ge2\), \(\beta-\la_n/\la_{2n}\ge\beta-\la_2/\la_4>0\). The sum thus controls the energy of all even modes except the constant and second Fourier modes of \(v_j\). The preceding estimate also gives \(Q(y_j)\to0\). It follows that the \(Q^{1/2}\)-distance to \(\operatorname{span}\{1,\cos2\theta,\sin2\theta\}\) tends to zero.

Since \(Q(v_j)\to1\), every subsequence has a further subsequence converging in \(Q^{1/2}\). Its limit has \(Q=1\) and \(J=0\). Indeed, \(B^{1/2}\) is continuous in this norm as the supremum of absolute inner products with unit vectors, and \eqref{eq:circle} gives continuity of the \(L^q\) norm. By strictness away from \(\M\), each limit belongs to \(\M\) and has \(B=1\). Hence \(B(v_j)\to1\). Conformal invariance of \(B\) and the sign reduction give \(B(u_j)\to1\), proving \eqref{eq:sequence}.

\clearpage
\begin{appendices}
\renewcommand{\theHequation}{app.\Alph{section}.\arabic{equation}}
\section{Rational verification}\label{app:rational}

Table~\ref{tab:rational} covers \(0.1\le t\le0.503\) and \(0\le\delta\le0.14\). For each case, the computation verifies \(A\le A_0\) in \eqref{eq:Alower} and bounds the right-hand side of \eqref{eq:arithmetic-upper}. Every displayed upper bound is below \(0.013\) after rescaling.

All entries can be verified by rational arithmetic. To enclose the logarithm of a positive rational \(a\), write \(a=2^n a_0\) with \(1\le a_0<2\).
For \(b_0=(a_0-1)/(a_0+1)\) use
\begin{equation}\label{eq:log-enclosure}
 2\sum_{j=0}^{11}\frac{b_0^{2j+1}}{2j+1}
 \le\log a_0\le
 2\sum_{j=0}^{11}\frac{b_0^{2j+1}}{2j+1}
 +\frac{2}{25(1-1/9)3^{25}},
\end{equation}
and the same bounds with \(b_0=1/3\) for \(\log 2\). Combine these intervals using \(\log a=n\log 2+\log a_0\), reversing the endpoints of the interval for \(\log 2\) when multiplying by a negative \(n\). For \(A\) take \(a=(1+\zeta)/(1-\zeta)\) and divide the upper bound for its logarithm by \(2\zeta\). Use upper bounds on logs in positive terms of \(I_+-I_-\) and lower bounds in negative terms. The bounds for \(\ell_-\) are determined by squaring consecutive integer multiples of \(10^{-6}\).

\begin{table}[!ht]
\caption{Rational bounds for \eqref{eq:Alower} and \eqref{eq:arithmetic-upper}, read down the left panel and then down the right panel. The three values of \(10^6\zeta\) correspond to \([d_-,d_+]\) equal to \([0,0.06]\), \([0.06,0.09]\), and \([0.09,0.14]\), respectively. Each bound column bounds \(10^5\) times the right-hand side of \eqref{eq:arithmetic-upper} for all three choices.}
\label{tab:rational}
\centering
\small
\setlength{\tabcolsep}{2pt}
\begin{tabular}{@{}rr|rrr|r@{\qquad}rr|rrr|r@{}}
\hline
\(1000l\) & \(1000u\) & \multicolumn{3}{c|}{\(10^6\zeta\)} & Bound & \(1000l\) & \(1000u\) & \multicolumn{3}{c|}{\(10^6\zeta\)} & Bound \\
\hline
100 & 170 & 810106 & 807644 & 803530 & 1289 & 437 & 442 & 970720 & 969074 & 966339 & 1266 \\
170 & 236 & 855000 & 852702 & 848867 & 1294 & 442 & 447 & 971796 & 970155 & 967429 & 1281 \\
236 & 289 & 893540 & 891419 & 887883 & 1288 & 447 & 452 & 972852 & 971217 & 968499 & 1291 \\
289 & 328 & 920126 & 918148 & 914854 & 1285 & 452 & 456 & 974005 & 972381 & 969682 & 1269 \\
328 & 356 & 936860 & 934984 & 931861 & 1268 & 456 & 460 & 974816 & 973197 & 970505 & 1271 \\
356 & 377 & 947226 & 945415 & 942403 & 1274 & 460 & 464 & 975615 & 974001 & 971316 & 1269 \\
377 & 393 & 954235 & 952470 & 949538 & 1273 & 464 & 469 & 976292 & 974676 & 971989 & 1289 \\
393 & 406 & 959049 & 957316 & 954436 & 1289 & 469 & 474 & 977259 & 975650 & 972972 & 1274 \\
406 & 416 & 962825 & 961121 & 958289 & 1275 & 474 & 480 & 978104 & 976496 & 973818 & 1272 \\
416 & 424 & 965542 & 963859 & 961061 & 1268 & 480 & 489 & 978922 & 977304 & 974608 & 1283 \\
424 & 431 & 967550 & 965880 & 963104 & 1276 & 489 & 503 & 980085 & 978448 & 975719 & 1191 \\
431 & 437 & 969269 & 967611 & 964856 & 1275 &  &  &  &  &  &  \\
\hline
\end{tabular}
\end{table}

\FloatBarrier
For example, the first row with \(d_-=0\), \(d_+=0.06\) uses
\(l=0.100\), \(u=0.170\), \(\zeta=0.810106\). Substitution gives
\(\ell_-=0.309970\), \(A<1.391593\), and \(A_0>1.391594\). The rational upper bound in \eqref{eq:arithmetic-upper} is below \(0.012889\) for this case. The last column gives an upper bound for all three cases in each row.
\end{appendices}

\section*{Declarations}

\proofheading{Competing interests.}
The authors declare that there are no competing interests.

\proofheading{Funding.}
Not applicable.

\proofheading{Author contributions.}
All four authors jointly carried out this work.

\proofheading{Data availability.}
No datasets were generated or analyzed in this study.

\end{document}